\documentclass[12pt, reqno]{amsart}

\usepackage{lmodern}
\usepackage{mathrsfs}
\usepackage{physics}
\usepackage{mathtools}
\usepackage{amsmath,amsfonts,latexsym,amssymb,mathrsfs}
\usepackage{comment,url,soul,microtype,color}
\usepackage{tikz, tikz-cd, graphicx, caption, float}
\usepackage[backref=page, bookmarks=false, 
colorlinks=true,
linkcolor=blue,
citecolor=blue,
filecolor=blue,
menucolor=blue,
urlcolor=blue]{hyperref}
 
\usepackage{csquotes}
\usepackage{amssymb}

\let\oldtocsection=\tocsection
\let\oldtocsubsection=\tocsubsection
\let\oldtocsubsubsection=\tocsubsubsection

\renewcommand{\tocsection}[2]{\hspace{0em}\oldtocsection{#1}{#2}}
\renewcommand{\tocsubsection}[2]{\hspace{3em}\oldtocsubsection{#1}{#2}}
\renewcommand{\tocsubsubsection}[2]{\hspace{6em}\oldtocsubsubsection{#1}{#2}}

\newtheorem{lemma}{Lemma}
\newtheorem{proposition}[lemma]{Proposition}
\newtheorem{definition/proposition}[lemma]{Definition/Proposition}

\newtheorem{theorem}[lemma]{Theorem}

\theoremstyle{definition}
\newtheorem{definition}[lemma]{Definition}
\newtheorem{remark}[lemma]{Remark}

\newtheorem*{example*}{Example}
\newtheorem{theorema}{Theorem}

\numberwithin{equation}{section}

\begin{document}

\title[On the Existence of Gabor Frames on Vector Bundles]{On the Existence of Gabor Frames on Vector Bundles}

\author{Dheeraj Kulkarni}
\address{Department of Mathematics, Indian Institute of Science Education and Research Bhopal, Bhopal, Madhya Pradesh - 462066, India}
\email{dheeraj@iiserb.ac.in}

\author{Vrushabh Pawar}
\address{Department of Mathematics, Indian Institute of Science Education and Research Bhopal, Bhopal, Madhya Pradesh - 462066, India}
\email{pawar22@iiserb.ac.in, vrushabhpawar14@gmail.com}



\begin{abstract}
We develop a framework for Gabor frames on vector bundles with windows in an $L^2$-bundle and establish their existence. Applying this framework, we construct a solution scheme for the transport equation on the tangent bundle $TS^n$ of the $n$-sphere and prove that the associated Gabor frame coefficients are invariant along characteristic curves. Finally, we present an alternative construction of Gabor frames on vector bundles via parallel transport.
\end{abstract}

\maketitle
\tableofcontents

\section{Introduction}
\subsection{Background and Motivation}
Gabor frames occupy a central place in modern time-frequency analysis, bridging concrete applications and deep theoretical structures. Originally introduced to decompose signals into localized time-frequency atoms, they have become 
indispensable tools in wireless communications (\cite{6853349},\cite{6871292}), image and audio processing (\cite{Christensen2015}, \cite{axioms8040106}), mathematical neuroscience (\cite{MR4686989}), and analysis of PDEs (\cite{BERRA201794}). Beyond their practical utility, Gabor frames are of substantial theoretical interest: their existence, duality, and density properties 
sit at a rich intersection of harmonic analysis (\cite{MR983366}), representation theory, operator algebras (\cite{GrBook}), symplectic geometry (\cite{deGosson:2013boe},\cite{MR4846323}) and non-commutative geometry (\cite{LUEF20091921}).

Since real-world models often require analysing signals defined over curved spaces rather than flat Euclidean domains, extending frame theory to manifolds and vector bundles has become an active line of research in recent years. In the finite-dimensional setting, geometric and topological methods have proven to be especially effective: Needham and Shonkwiler (\cite{MR4202219},\cite{MR4456799}) used symplectic geometry and Lie theory---such as coadjoint orbits and moment maps---to study the topology and geometry of spaces of frames. Ballas, Needham and Shonkwiler (\cite{MR4883097}) recently extended finite-dimensional frame theory to arbitrary vector bundles.

In the infinite-dimensional setting of Gabor analysis, Liontou and Marcolli introduced a contact-geometric framework, first constructing Gaussian Gabor frames on $3$-dimensional cotangent sphere bundles to model the primary visual cortex (\cite{MR4686989}), and later generalising the construction to cotangent sphere bundles in all dimensions (\cite{liontou2023gaborframeshigherdimensional}). In their approach, the contact structure (specifically, the Legendrian circle bundle of contact elements together with its Reeb vector field and an almost-complex structure on the tangent bundle) is used to prescribe a framed lattice bundle; moreover, a key component of their proof strategy in both articles utilises a modified Bargmann--Fock transform, motivated by Gr\"ochenig's use of the transform in \cite{Gr2} to establish sufficient conditions for lattices to generate a Gabor frame with a Gaussian window. As such, the Liontou--Marcolli framework in its present form is specific to the Gaussian window function.

The need for further applications and the existence of Liontou-Marcolli framework raises the following two natural questions:
\begin{enumerate}
    \item Are contact structures fundamentally required to construct Gabor frames in geometric settings?
    \item Can the theory be extended beyond Gaussian windows to more general $L^2$-window functions?
\end{enumerate}

The primary purpose of this article is to show that the answer to the first question is \emph{no}, and to the second is \emph{yes}. Despite the elegance of contact geometry in neurogeometric models, contact structures play an auxiliary role in producing Gabor frames. By isolating the analytical and bundle-theoretic mechanisms actually responsible for the frame property, we decouple the existence of Gabor frames from both contact geometry and the Bargmann--Fock transform, obtaining a broader and more intrinsic framework over general vector bundles.

\subsection{Main results}
To formulate our main results without heavy preliminaries, consider the following setup. Suppose $E$ is an oriented smooth manifold with a specified volume form $\mathrm{vol}_E$. To extend the Gabor analysis framework from Euclidean space to $E$, we need an analogue of translation and modulation operators on $L^2(E)$. This motivates us to consider smooth manifolds $E$ that arise as the total space of a vector bundle $(E,\pi_E,M)$, where $M$ is a smooth $n$-dimensional manifold and $E$ is equipped with a bundle metric $g_E$. Using the vector bundle structure on $E$, one can study functions $f \in L^2(E)$ fiberwise via their restrictions $f|_{E_p}$, parametrised by the base manifold $M$. This approach suggests developing a framework of fiberwise smoothly varying Gabor frames on vector bundles, extending the work of Liontou and Marcolli in \cite{MR4686989} and \cite{liontou2023gaborframeshigherdimensional}. Our main existence result for Gabor frames on vector bundles is as follows:
\begin{theorema}[Theorem \ref{Main Theorem}]
For every Gabor frame $\mathcal{G}(\Psi_{\mathbb{R}^k},\Lambda_{\mathbb{R}^k})$ in $L^2(\mathbb{R}^k)$, there exists a $L^2$-bundle section $\Psi : M \rightarrow L^2(E)$ and a lattice bundle $\Lambda \subset E \oplus E^*$ which is non-degenerate on an open dense conull subset $U$ of $M$ such that $\mathcal{G}(\Psi,\Lambda)$ is a Gabor frame on $L^2(E)$-bundle.
\end{theorema}

The proof technique is adaptable to settings of practical interest, and it opens a natural avenue for theoretical investigation of the interplay between bundle curvature and Gabor frames. To illustrate the utility of the framework developed, we establish the following two results:

First, we establish a solution scheme for the transport equation on $TS^n$ with respect to the geodesic vector field for the round metric, with initial data given in terms of Gabor frame coefficients. Next, we prove an existence result for Gabor frames over geodesics such that the Gabor frame coefficients of the solution $f$ remain invariant along a characteristic curve:

\begin{theorema}[Theorem \ref{Theorem2}]
Let $(S^n,g_{\mathrm{round}})$ denote the unit $n$-sphere with standard round metric. Let $f : TS^n \times \mathbb{R} \rightarrow \mathbb{C}$ be the unique smooth solution of the homogeneous transport equation on $TS^n$ with respect to the geodesic vector field $X_{g_\mathrm{round}}$ and prescribed smooth initial function $f_0$ which is $L^2$-integrable with respect to the Liouville measure on $TS^n$. Let $\gamma_{(x_0,v_0)}$ denote the unique geodesic for which $\gamma_{(x_0,v_0)}(0)=x_0$ and $\dot \gamma_{(x_0,v_0)}(0)=v_0$ and let $(x(t),v(t)):=(\gamma_{(x_0,v_0)}(t), \dot \gamma_{(x_0,v_0)}(t))$. Then there exists a Gabor frame $\mathcal{G}(\Psi_{\gamma_{(x_0,v_0)}},\Lambda_{\gamma_{(x_0,v_0)}}):=\bigsqcup_{p \in \gamma_{(x_0,v_0)}} \mathcal{G}(\Psi_p,\Lambda_p)$ on $L^2(TS^n\lvert_{\gamma_{(x_0,v_0)}})$-bundle with a dual Gabor frame $\tilde \Psi_p$ in each fiber $L^2(T_pS^n)$ such that the following equality holds for each $t \in \mathbb{R}$ :

\begin{align*}
    f_t\lvert_{T_{x(t)}S^n}(v(t)) = \sum_{\lambda_{x(t)}\in \Lambda_{x(t)}}  \langle f_0\lvert_{T_{x_0}S^n}, \rho(\lambda_{x_0})\Psi_{x_0} \rangle   \rho(\lambda_{x(t)}\Psi_{x(t)}) \tilde \Psi_{x(t)}(v(t))
\end{align*}
\end{theorema}

We also remark that the same solution scheme for the transport equation works for the tangent bundle $TM$ of any closed, smooth, oriented Riemannian manifold $(M,g)$. Moreover, the proof strategy of Theorem B (Theorem~\ref{Theorem2}) can be used to conclude the existence of Gabor frames over geodesics of $M$ such that the Gabor frame coefficients of the solution remain invariant along a characteristic curve.

We then generalize the proof scheme described in Theorem B (Theorem~\ref{Theorem2}) to an open cover $\{U_{\alpha}\}_{\alpha \in J}$ consisting of local trivialisations of the given vector bundle, where each $U_{\alpha}$ is diffeomorphic to the standard open ball $B^n$. Let $p_{\alpha} \in U_{\alpha}$ be the point corresponding to the center, and let $\gamma_{(p_{\alpha},\theta)} : [0,1) \rightarrow U_{\alpha}$ denote the corresponding foliating curves in $U_{\alpha}$ indexed by the center $p_{\alpha}$ and a radial direction $\theta \in B^n$. We obtain a new construction of Gabor frames on the $L^2$-bundle via parallel transport:

\begin{theorema}[Theorem \ref{Theorem3}]
Let $\nabla^E$ denote a connection on $E$ which is metric compatible with $g_E$. Then for each $\alpha \in J$ and $\theta \in B^n$, there exists a Gabor frame $\mathcal{G}(\Psi_{\gamma_{(p_\alpha,\theta)}},\Lambda_{\gamma_{(p_\alpha,\theta)}}):= \bigsqcup_{t \in [0,1)} \mathcal{G}(\Psi_{\gamma_{(p_{\alpha},\theta)}(t)}, \Lambda_{\gamma_{(p_{\alpha},\theta)}(t)})$ on the $L^2(E \lvert_{\gamma_{(p_{\alpha},\theta)}})$-bundle with a dual Gabor frame $\tilde \Psi_{\gamma_{(p_{\alpha},\theta)}(t)} $ in each fiber $L^2(E_{{\gamma_{(p_{\alpha},\theta)}(t)}})$ which is generated by the parallel transport map with respect to $\nabla^E$.
\end{theorema}

\subsection{Organisation of the article}
The remainder of the article is organised as follows. Section~\ref{2} develops the
theory of Gabor frames on vector bundles. In Section~\ref{2.1}, we extend the notion
of Gabor frames to arbitrary finite-dimensional inner product spaces. In Section~\ref{2.2}, we associate an $L^2$-bundle to an oriented vector bundle
$(E, \pi_E, M)$ equipped with a bundle metric and prove that it admits the
structure of a measurable Hilbert bundle, whose sections serve as candidate
window functions. Section~\ref{2.3} introduces lattice bundles on $E \oplus E^*$,
formulates Gabor frames on vector bundles via sections of the $L^2$-bundle and
a lattice bundle, and establishes our main existence theorem. Section~\ref{2.4}
examines the behavior of Gabor frames under pullbacks of vector bundles.
Finally, Section~\ref{3} illustrates the utility of this framework: Section~\ref{3.1}
presents an application to PDEs, and Section~\ref{3.2} extends the underlying method of Section~\ref{3.1}
to yield an alternative construction of Gabor frames on vector bundles.

\subsection*{Acknowledgements} The second author acknowledges the fellowship provided by the Council of Scientific and Industrial Research (CSIR), India, under File No. 09/1020(15618)/2022-EMR-I, during his Ph.D. programme at the Indian Institute of Science Education and Research (IISER) Bhopal.

\subsection*{AI Disclosure}
Google NotebookLM was used solely for preliminary brainstorming related to Section~\ref{3.1}. No mathematical solutions or proofs are AI-generated.

\section{Gabor frames on vector bundles}\label{2}

\subsection{Gabor frames on inner product spaces}\label{2.1}

Before we proceed to establish the existence of Gabor frames on vector bundles, we first describe the theory of Gabor frames on arbitrary finite-dimensional inner product spaces.

Assume that $V$ is equipped with an orientation. Let $d\lambda_V$ denote the Lebesgue measure on $V$ induced by the inner product and orientation. With respect to this Lebesgue measure, define the corresponding space of complex-valued functions $L^2(V)$ equipped with its canonical Hilbert space structure. Note that $L^2(V)$ is a complex separable Hilbert space. We extend the notion of Gabor frames to $L^2(V)$ in a way that is exactly analogous to $L^2(\mathbb{R}^k)$:

\begin{definition}[\emph{Gabor frame on $V$}]
Let $\Psi \in L^2(V)$ and $\Lambda \subset V \oplus V^*$ denote a lattice. If $\lambda=(v,\xi) \in V \oplus V^*$, we can define a map $\rho(\lambda)\Psi : V \rightarrow \mathbb{C}$ by $\rho(\lambda)\Psi(u):= e^{(2\pi i \xi(u))} \Psi(u - v), \forall u \in V$. Note that, $\rho(\lambda)\Psi \in L^2(V)$. The \emph{Gabor system} associated to $\Psi$ and $\Lambda$ is defined as $\mathcal G(\Psi, \Lambda) = \{\rho(\lambda)\Psi | \lambda \in \Lambda \}$.

The Gabor system $\mathcal{G}(\Psi, \Lambda)$ is said to be a \emph{Gabor frame} if there exist constants $A, B > 0$ such that the following holds:
    \begin{center}
        $A \norm{f}^2 \leq \sum_{\lambda \in \Lambda} \lvert \langle f, \rho(\lambda)\Psi\rangle \rvert^2 \leq B \norm{f}^2, \forall f \in L^2(V)$
    \end{center}

\end{definition}

\begin{definition}[\emph{Dual Gabor frame on $V$}]
Suppose $\mathcal{G}(\Psi,\Lambda)$ is a Gabor frame on $L^2(V)$. A function $\Phi \in L^2(V)$ is said to be a dual Gabor frame of $\Psi$ if the following reconstruction property holds unconditionally for all $f \in L^2(V)$:
\begin{align*}
    f = \sum_{\lambda \in \Lambda} \langle f, \rho(\lambda)\Psi \rangle \rho(\lambda)\Phi = \sum_{\lambda \in \Lambda} \langle f, \rho(\lambda)\Phi \rangle \rho(\lambda)\Psi
\end{align*}
 
\end{definition}

We now explain a method that allows us to transfer the theory of Gabor frames from one real $k$-dimensional inner product space to another.

\begin{proposition}[\emph{Transfer principle}]
{\label{transfer_principle}}
Let $V$ and $W$ denote two real, oriented $k$-dimensional inner product spaces. Let $\mathcal{G}(\Psi,\Lambda)$ be a Gabor system on $L^2(V)$. Then, corresponding to every choice of an orthonormal basis $\mathcal{B}_V$ of $V$ and an orthonormal basis $\mathcal{B}_W$ of $W$, there exist a unitary isomorphism $U: L^2(V) \rightarrow L^2(W)$ and a linear isomorphism $S: V \oplus V^* \rightarrow W \oplus W^*$ such that $\mathcal{G}(\Psi,\Lambda)$ is a Gabor frame on $L^2(V)$ if and only if $\mathcal{G}(U\Psi, S\Lambda)$ is a Gabor frame on $L^2(W)$. Furthermore, $\Phi \in L^2(V)$ is a dual Gabor frame of $\Psi$ if and only if $U\Phi$ is a dual Gabor frame of $U\Psi$, and both Gabor systems satisfy the Gabor frame inequality with the same lower and upper frame bounds.
    
\end{proposition}

\begin{proof}
    Let us assume that $\mathcal{G}(\Psi,\Lambda)$ is a Gabor frame on $L^2(V)$. Define a linear map $T: V \rightarrow W$ by sending ordered orthonormal basis $\mathcal{B}_V$ of $V$ to ordered orthonormal basis $\mathcal{B}_W$ of $W$. Note that, $T$ is a linear isomorphism. Let $T^* : W^* \rightarrow V^*$ denote the corresponding induced linear isomorphism on dual spaces. 
    
    Define a linear map $S: V \oplus V^* \rightarrow W \oplus W^*$ by $S(v,\xi)=(Tv,(T^*)^{-1}\xi)$ for all $(v,\xi) \in V \oplus V^*$. Note that $S$ is a linear isomorphism. Define a map $U : L^2(V) \rightarrow L^2(W)$ by $U([f]_{L^2(V)}) := [f \circ T^{-1}]_{L^2(W)}$. This map is well defined because $f=g$ a.e.~in $L^2(V)$ implies $f \circ T^{-1} = g \circ T^{-1}$ a.e.~in $L^2(W)$. Furthermore, since $T$ is an orthogonal transformation, it follows that $U$ is a unitary linear isomorphism.

    Assume that $\mathcal{G}(\Psi,\Lambda)$ is a Gabor frame on $L^2(V)$. To show that $\mathcal{G}(U\Psi,S\Lambda)$ is a Gabor frame on $L^2(W)$, it is sufficient to prove that, for fixed $f \in L^2(V)$ and $\lambda=(v,\xi) \in \Lambda$, we have $\langle f, \rho(\lambda)\Psi \rangle_{L^2(V)} = \langle Uf, \rho(S\lambda)U\Psi \rangle_{L^2(W)}$. This ensures that the frame inequality holds in $L^2(W)$ for all $g \in L^2(W)$, since $U$ is a one-to-one correspondence. This is equivalent to proving that $\langle Uf, U(\rho(\lambda)\Psi) \rangle_{L^2(W)} = \langle Uf, \rho(S\lambda)U\Psi \rangle_{L^2(W)}$, since $U$ is a unitary map. Thus, it is sufficient to prove that $U(\rho(\lambda)\Psi) = \rho(S\lambda)U\Psi$.

    Since $S$ is a linear isomorphism such that $S|_V = T$, we have for any $w \in W$ : 
\begin{align*}
U(\rho(\lambda)\Psi)(w) 
&= (\rho(\lambda)\Psi)\circ T^{-1} (w)\\ 
&= e^{2\pi i \xi(T^{-1} w)} \Psi(T^{-1}w - v)\\
&=e^{2\pi i ((T^*)^{-1}\xi)(w)} \Psi(T^{-1}w - v)\\
&= e^{2\pi i ((T^*)^{-1}\xi)(w)} (\Psi \circ T^{-1})(w-Tv)\\
&= \rho(S\lambda)(\Psi \circ T^{-1})(w)\\
&= \rho(S\lambda) U\Psi (w)
\end{align*}

This implies that the claim is true and therefore $\mathcal{G}(U\Psi,S\Lambda)$ is a Gabor frame on $L^2(W)$. By the symmetry of the argument, we conclude that if $\mathcal{G}(U\Psi,S\Lambda)$ is a Gabor frame on $L^2(W)$ then $\mathcal{G}(\Psi,\Lambda)$ is a Gabor frame on $L^2(V)$. 

Let us assume that $\Phi \in L^2(V)$ is dual Gabor frame of $\Psi$. By definition, it means that for every $f \in L^2(V)$ we have the following decomposition : 
\begin{center}
$f = \sum_{\lambda \in \Lambda} \langle f,\rho(\lambda)\Psi\rangle_{L^2(V)} \rho(\lambda)\Phi = \sum_{\lambda \in \Lambda} \langle f, \rho(\lambda)\Phi \rangle_{L^2(V)} \rho(\lambda)\Psi$
\end{center}

Let $g \in L^2(W)$. As $U$ is a bijection, there exists $f \in L^2(V)$ such that $g = Uf$. Hence,
\begin{align*}
    g &= Uf \\
      &= U(\sum_{\lambda \in \Lambda} \langle f,\rho(\lambda)\Psi\rangle_{L^2(V)} \rho(\lambda)\Phi) \\
      &= \sum_{\lambda \in \Lambda} \langle f, \rho(\lambda)\Psi \rangle_{L^2(V)} U(\rho(\lambda)\Phi) \text{   ...(boundedness of $U$ and unconditional convergence)} \\
      &= \sum_{S\lambda \in S\Lambda} \langle Uf, \rho(S\lambda)U\psi  \rangle_{L^2(W)} \rho(S\lambda)U\Phi \\
      &=\sum_{S\lambda \in S\Lambda} \langle g, \rho(S\lambda)U\Psi \rangle_{L^2(W)} \rho(S\lambda) U\Phi
\end{align*}

Using the decomposition of $f$ with respect to $\Psi$ instead of $\Phi$, using similar argument as above, we can deduce that 
$g = \sum_{S\lambda \in S\Lambda} \langle g, \rho(S\lambda)U\Phi \rangle_{L^2(W)} \rho(S\lambda) U\Psi$. Hence, $U\Phi$ is a dual Gabor frame of $U\Psi$. By the symmetry of the argument, we conclude the converse statement as well.

Furthermore, since $\norm{f}_{L^2(V)} = \norm{Uf}_{L^2(W)}$ and $\langle f, \rho(\lambda)\Psi \rangle_{L^2(V)} = \langle Uf, \rho(S\lambda)U\Psi \rangle_{L^2(W)}$ for each $\lambda \in \Lambda$, both Gabor systems satisfy the Gabor frame inequality with same lower and upper frame bounds.

\end{proof}

\begin{remark}
    Note that the above maps also preserve Gabor frame coefficients, as well as the property of being a Gabor frame and the frame bounds.
\end{remark}

\begin{remark}
If $W = \mathbb{R}^k$ with its standard inner product structure, then the above proposition allows us to check whether the Gabor system defined on $L^2(V)$ is a Gabor frame, by checking the corresponding Gabor system on $L^2(\mathbb{R}^k)$ using methods available for Gabor frames on $L^2(\mathbb{R}^k)$.

\end{remark}

One of the important results on sufficient conditions for existence of Gabor frames on $L^2(\mathbb{R}^k)$ is Walnut's theorem (see \cite{GrBook}) for windows belonging to Wiener amalgam space.

In light of the previous remark, we lay down preliminaries to establish Walnut's theorem in the current setting of arbitrary inner product spaces:

\begin{definition}[\emph{Wiener amalgam space on $V$}]
    Given an orthonormal basis  $\mathcal B =(v_j)_{j=1}^k$ of an inner product space V, define the unit hypercube associated to $\mathcal{B}$ by $Q_{\mathcal{B}}= \{ \sum_{j=1}^k c_j v_j \lvert 0 \leq c_j \leq 1, \forall 1 \leq j \leq k\}$. Let $\Lambda_{\mathcal{B}} = \{\sum_{j=1}^k n_j v_j \lvert n_j \in \mathbb{Z} \}$ denote the integer lattice spanned by $\mathcal{B}$. We define the corresponding space $W_\mathcal B (V)$ called the \emph{Wiener amalgam space associated to $\mathcal{B}$} as follows :
    \begin{center}
    $W_\mathcal{B}(V) := \{ f \in L^{\infty}(V) \lvert \sum_{m \in \Lambda_{\mathcal{B}}} \text{ess sup}_{x \in Q_\mathcal{B}} \abs{f(x+m)} < \infty \}$
    \end{center}

\end{definition}

We now prove that this definition is independent of the choice of orthonormal basis:

\begin{lemma}{\label{lemma11}} If $\mathcal{B}$ and $\mathcal{B'}$ denote two orthonormal bases of V then $W_\mathcal{B}(V) = W_\mathcal{B'}(V)$.
    
\end{lemma}

\begin{proof}
    Assume that $f \in W_{\mathcal{B}}(V)$. We will deduce $\sum_{n \in \Lambda_{\mathcal{B'}}} \text{ess sup}_{y \in Q_\mathcal{B'}} \abs{f(y+n)} < \infty$. Fix $n \in \Lambda_{\mathcal{B'}}$. In the translated hypercube $Q_{\mathcal{B'}}+n$, there exist interior points $m_1,...,m_r$ such that $m_j \in \Lambda_{\mathcal{B}}$ for each $1 \leq j \leq r$. Note that, the number $r$ is independent of the chosen hypercube $Q_{\mathcal{B'}}+n$ as the volume of the hypercube does not change with respect to $n$ and all points in the lattice $\Lambda_{\mathcal{B}}$ are uniformly spaced. Now cover the hypercube $Q_{\mathcal{B'}}+n$ by all hypercubes of the form $Q_{\mathcal{B}} + m'$ such that at least one of $m_1,....,m_r$ is a vertex point of $Q_{\mathcal{B}} + m'$. Let us denote the union of all such finitely many covering hypercubes by $A_n$.

    Note that, $\text{ess sup}_{Q_{\mathcal{B'}}+n} \abs{f} \leq \text{ess sup}_{A_n} \abs{f} = \text{max}\{\text{ess sup}_{Q_{\mathcal{B}}+ m'} \abs{f} : Q_{\mathcal{B}}+m' \subset A_n \} $. Thus, essential supremum over the translated hypercube $Q_{\mathcal{B'}}+n$ is dominated by one of the translated hypercubes $Q_{\mathcal{B}}+m'$. If we vary $n$ over the lattice $\Lambda_{\mathcal{B}'}$, we can repeat the same argument and any $Q_{\mathcal{B}}+m$ with $m \in \Lambda_{\mathcal{B}}$ will occur as hypercube with maximum essential supremum in above argument at most a positive integer $N$ times with $N$ being independent of choice of $m$. Hence,
    \begin{center}
        $\sum_{n \in \Lambda_{\mathcal{B'}}} \text{ess sup}_{y \in Q_\mathcal{B'}} \abs{f(y+n)} \leq N \sum_{m \in \Lambda_{\mathcal{B}}} \text{ess sup}_{x \in Q_\mathcal{B}} \abs{f(x+m)} < \infty$ 
    \end{center}

    Thus, we conclude that $f \in W_{\mathcal{B'}}(V)$. By the symmetry of the argument, we can deduce the reverse containment as well and hence conclude that the two spaces are equal. 
    
\end{proof}

\begin{remark}
    Taking the previous lemma into account, from here onwards we use the notation $W(V)$ to denote the Wiener amalgam space $W_{\mathcal{B}}(V)$ defined for any orthonormal basis $\mathcal{B}$.
\end{remark}

\begin{remark}
Given an orthonormal basis $\mathcal B$ of an inner product space $V$, the Wiener amalgam space $W(V)$ is isometrically isomorphic to the standard Wiener amalgam space $W(\mathbb{R}^k)$ via a unitary map $U : L^2(V) \rightarrow L^2(\mathbb{R}^k)$ given in the proof of the transfer principle. Thus, the problem of finding sufficient conditions for the existence of Gabor frames on $L^2(V)$ with window in $W(V)$ can be effectively resolved using the transfer principle and Walnut's theorem (see \cite{GrBook}) in $L^2(\mathbb{R}^k)$.
\end{remark}

\subsection{Formal $L^2$-bundle as a measurable Hilbert bundle}\label{2.2} 
Let $M$ be a closed, orientable smooth $n$-dimensional manifold with $n \geq 1$. Suppose $(E,\pi_E,M)$ denotes a smooth orientable rank $k$ real vector bundle where $E$ is the total space, $\pi_E :E \rightarrow M$ is the bundle projection map and $M$ is the base space. Let $\Sigma_M$ denote the Borel $\sigma$-algebra on $M$.

Let us equip $E$ with a smooth bundle metric $g_E$ and for each $p \in M$, let $vol_{g_{E_p}}$ denote the induced volume form due to the inner product $g_{E_p}$ and chosen orientation on each $E_p$. Let $\tilde\Sigma_{p}$ denote the Borel $\sigma$-algebra on $E_p$ and let $d\tilde \lambda_p$ denote the induced measure on $E_p$ from the volume form $vol_{g_{E_p}}$.

\begin{remark}\label{remark1}For each $p \in M$, let us denote the completion of the measure space $(E_p,\tilde\Sigma_p,d\tilde\lambda_p)$ by $(E_p,\Sigma_p,d\lambda_p)$. We call $d\lambda_p$ the Lebesgue measure on $E_p$, which assigns the value $1$ to any cube that is spanned by an orthonormal basis of $E_p$. Throughout the article, we work with the above complete measure-space structure on each fiber of the total space $E$.
\end{remark}

For each $p \in M$, we can now associate the fiber $E_p$ with a corresponding space of Borel-measurable, complex-valued functions that are $L^2$-integrable as follows:

\begin{definition}[\emph{Formal $L^2$-bundle}]\label{definition2} For each $p \in M$, define
\[\mathcal{L}^2(E_p):=\{f:E_p\rightarrow \mathbb{C}\mid f \text{ is Borel} \text{ measurable and } \int_{E_p} \abs{f}^2 d\lambda_p < \infty\} \]

For $f,g \in \mathcal{L}^2(E_p)$, define an equivalence relation  ${\sim}$ as : $f \sim g$ \emph{iff} $f=g$, $d\lambda_p$-a.e. We can now define the $L^2$-space corresponding to each fiber $E_p$ as follows :
\[L^2(E_p) := \mathcal{L}^2(E_p)/{\sim}\]
$L^2(E_p)$ forms a complex separable Hilbert space with respect to its canonical vector space structure and complex valued inner product.

The \emph{formal $L^2$-bundle} corresponding to the vector bundle $(E,\pi_E,M)$ is defined as the triple $(L^2(E),\pi,M)$ where, $L^2(E):= \bigsqcup_{p \in M} L^2(E_p)$ and $\pi:L^2(E) \rightarrow M$ is the canonical projection map.
    
\end{definition}

\begin{definition}[\emph{Formal $L^2$-bundle section}] A map $F:M \rightarrow L^2(E)$ is said to be a \emph{formal $L^2$-bundle section} if it satisfies the following properties :
\begin{itemize}
    \item[i)] $\pi \circ F = Id_M $ where $\pi:L^2(E)\rightarrow M$ is the canonical projection map.
    \item[ii)] $\norm{F}:M\rightarrow \mathbb{R}$ defined as, $p \rightarrow \norm{F(p)}_{L^2}$ is a Borel measurable map.
\end{itemize}

\end{definition}

\begin{remark} Throughout the article, let $\Gamma(L^2(E))$ denote the set of all formal $L^2$-bundle sections. From here onwards, we use the notation ``$F(p)\in L^2(E_p)$" interchangeably to refer either to the $L^2$-equivalence class of a function or to a particular representative of that $L^2$-equivalence class, as the context requires.
\end{remark}

We wish to show that the formal $L^2(E)$-bundle admits the structure of a measurable Hilbert bundle. Let us first recall the definition of a measurable Hilbert bundle (referred to as ``measurable field of Hilbert spaces" in \cite{MR2198813}).

\begin{definition}[\emph{Measurable Hilbert bundle }\cite{MR2198813}]
A \emph{measurable Hilbert bundle} $\mathcal{H}$ on a Borel space $(X, \Sigma)$ is
a pair $(\{\mathcal{H}_x\}_{x \in X}, \Gamma_\mathcal{H})$, where $\mathcal{H}_x$ is an $X$-indexed family of Hilbert spaces, and $\Gamma_\mathcal{H} = \Gamma$ is a linear subspace of $\prod_{x \in X} \mathcal{H}_x$ (the product as vector spaces) satisfying the following properties:
\begin{itemize}
\item[i)] $\forall \xi \in \Gamma$, $x \mapsto \norm{\xi(x)}_x$ is measurable.

\item[ii)] For all $\eta \in \prod_{x \in X} \mathcal{H}_x$, the measurability of $x \mapsto \langle{\eta}(x) , \xi(x)\rangle_x$ for all $\xi \in \Gamma$ implies $\eta \in \Gamma$.

\item[iii)] $\exists \{\xi_i\}_{i=1}^{\infty} \subset \Gamma$ such that $span\{\xi_i(x)\}_{i=1}^{\infty}$ is dense in $\mathcal{H}_x$ for all $x \in X$.
\end{itemize}
    
\end{definition}

\begin{proposition}\label{L^2 Hilbert bundle}
    $(L^2(E), \Gamma(L^2(E)) )$ admits the structure of a measurable Hilbert bundle on the space $(M,\Sigma_M)$.
\end{proposition}

\begin{proof} If $F \in \Gamma(L^2(E))$ then it follows that $p \rightarrow \norm{F(p)}_{L^2}$ is a measurable map by definition. Suppose $F \in \prod_{p \in M}{L^2(E_p)}$ is such that the map $p \rightarrow \langle{F(p),G(p)}\rangle$ is a measurable map for every $G \in \Gamma(L^2(E))$. We need to show that $F \in \Gamma(L^2(E))$.

The condition $\pi \circ F = Id_M$ directly follows from the assumption that $F \in \prod_{p \in M}{L^2(E_p)}$. To verify the measurability condition, let us first choose an orthonormal basis $(G_j^p)_{j=1}^{\infty}$ in $L^2(E_p)$ for each $p \in M$. Such a choice is possible since $L^2(E_p)$ is a separable Hilbert space for each $p \in M$. For each $j \geq 1$, define a map $G_j:M \rightarrow L^2(E)$ by $G_j(p):=G_j^p$. Note that $\pi \circ G_j = Id_M$ and $\norm{G_j}:M \rightarrow \mathbb{R}$ is the constant map equal to $1$, since $\norm{G_j^p}=1$ for each $p \in M$. Thus, $\norm{G_j}$ is a measurable map for each $j \geq 1$. Therefore, $G_j \in \Gamma(L^2(E))$ for each $j \geq 1$.

As $(G_j^p)_{j=1}^{\infty}$ is an orthonormal basis of $L^2(E_p)$, there exist unique scalars $(c_j^p)_{j=1}^{\infty}$, given by $c_j^p:=\langle F(p),G_j^p\rangle$, such that $F(p)=\sum_{j=1}^{\infty} c_j^p \, G_j^p$. For each $n \geq 1$, define the $n$th truncation map $F_n : M \rightarrow L^2(E)$ by $F_n(p):=\sum_{j=1}^n \langle F(p),G_j(p) \rangle \, G_j(p)$. Since $G_j \in \Gamma(L^2(E))$, the map $p \mapsto \langle F(p),G_j(p) \rangle$ is measurable by assumption. Hence, the map $p \mapsto \sqrt{\sum_{j=1}^n \abs{\langle F(p),G_j(p) \rangle}^2}$ is measurable; that is, $p \mapsto \norm{F_n(p)}$ is measurable.

Let $f:M \rightarrow \mathbb{R}$ be the map defined by $f(p):= \norm{F(p)}^2$. For each $n \geq 1$, define $f_n:M \rightarrow \mathbb{R}$ as $f_n(p):= \norm{F_n(p)}^2$. Then $(f_n)_{n=1}^\infty$ is a sequence of non-negative, monotonically increasing, measurable functions on $M$. Furthermore, $\sup_{n} f_n = f$ holds pointwise. By monotone convergence theorem, we conclude that $p \rightarrow f(p)$ is a measurable map. Hence, it follows that $p \rightarrow \norm{F(p)}$ is a measurable map. Thus, we conclude that $F \in \Gamma(L^2(E))$.

For each $j \geq 1$, as the sections $G_j \in \Gamma(L^2(E))$ constructed above are such that $(G_j(p))_{j=1}^\infty$ forms an orthonormal basis in $L^2(E_p)$ for each $p \in M$, it follows that $span\{G_j(p)\}_{j=1}^\infty$ is dense in $L^2(E_p)$ for each $p \in M$. Thus we conclude that $(L^2(E),\Gamma(L^2(E)))$ admits the structure of a measurable Hilbert bundle on the space $(M,\Sigma_M)$.
\end{proof}

\begin{remark}
    To extend the Gabor analysis framework on the total spaces of vector bundles, the measurable Hilbert bundle structure provides us a class of windows to focus on, namely those which are measurable sections of the $L^2$-bundle.
\end{remark}

\subsection{Existence of Gabor frames on vector bundles}\label{2.3} We now extend the notion of Gabor frames from $L^2(\mathbb{R}^k)$ to the $L^2(E)$-bundle, equipped with the structure of a measurable Hilbert bundle. These extensions are motivated by the notion of Gabor frames as defined by Liontou and Marcolli in \cite{liontou2023gaborframeshigherdimensional}. We first introduce preliminary notions of a lattice bundle and a Gabor system on the bundle as follows:

\begin{definition}[\emph{Lattice bundle}]
Given a rank $k$ real vector bundle $(E,\pi_E,M)$, a subset $\Lambda \subset E \oplus E^* $ is said to be a \emph{lattice bundle} if it satisfies the following properties :
\begin{itemize}
    \item[i)] \emph{Fiberwise lattice} : $ \Lambda = \bigsqcup_{p \in M} \Lambda_p$, where $\Lambda_p \subset E_p \oplus E_p^*$ is a lattice (i.e., a free $\mathbb{Z}$-module) for each $p \in M$. 
    \item[ii)] \emph{Smoothly varying} : There exists an open dense conull set $U \subset M$ such that for each $p \in U$, there exists a neighborhood $W_p \underset{open}{\subset}U$ and smooth sections $X_1 = (v_1,\xi_1),\ldots,X_{2k} =(v_{2k}, \xi_{2k})$ on $W_p$ such that $\Lambda_q = \{\sum_{j=1}^{2k} m_j X_j(q) \mid m_j \in \mathbb{Z}, \forall  1\leq j \leq 2k\}$ for each $q \in W_p$.
    \item[iii)] \emph{Non-degeneracy} : For each $p \in U$, the lattice $\Lambda_p$ is of maximal rank $2k$.
\end{itemize} 
\end{definition}

\begin{remark}
    For a general closed smooth manifold $M$, due to topological obstructions, it is not always possible to guarantee the existence of a smoothly varying lattice bundle which is non-degenerate everywhere on $M$. Therefore, in the above definition, we are restricting the smoothly varying and non-degeneracy condition to an open dense conull subset of $M$. 
\end{remark}

\begin{remark}\label{remark19}
    Note that, in \cite{liontou2023gaborframeshigherdimensional}, a notion of framed lattice bundle is defined that is required to be non-degenerate over an open dense set. We add the conull property to ensure that an $L^2$-function on a vector bundle is captured up to $L^2$-equivalence, and that information about the function is not lost on a subset of $M$ of positive measure where the lattice bundle is degenerate.
\end{remark}

\begin{definition}[\emph{Gabor system}]
Let $\Psi \in \Gamma(L^2(E))$ be a $L^2$-bundle section. Suppose $\Lambda = \bigsqcup_{p \in M} \Lambda_p \subset E \oplus E^*$ denotes a lattice bundle. If $X_p = (v_p,\xi_p) \in E_p \oplus E_p^*$, we can define a map $\rho(X_p)\Psi_p: E_p \rightarrow \mathbb{C}$ by $\rho(X_p)\Psi_p(u):= e^{2 \pi i \xi_p(u)}\Psi(u-v_p), \forall u \in E_p$. Note that, $\rho(X_p)\Psi_p \in L^2(E_p)$.

For each $p \in M$, let $\mathcal{G}(\Psi_p,\Lambda_p) = \{\rho(X_p)\Psi_p \mid X_p \in \Lambda_p\}$. A \emph{Gabor system} $\mathcal{G}(\Psi,\Lambda)$ on $L^2(E)$-bundle is defined as, $\mathcal{G}(\Psi,\Lambda):= \bigsqcup_{p \in M} \mathcal{G}(\Psi_p,\Lambda_p)$.
\end{definition}

\begin{remark}
    If $X=(v,\xi) \in \Gamma(E \oplus E^*)$ and the map $\rho(X)\Psi : M \rightarrow L^2(E)$ is defined by $\rho(X)\Psi(p):= \rho(X_p)\Psi_p$, then $\rho(X)\Psi \in \Gamma(L^2(E))$. 
    
\end{remark}

With this preparation, we define Gabor frames on $L^2(E)$-bundle as follows :

\begin{definition}[\emph{Gabor frames on $L^2$-bundle}]
    Let $\Psi \in \Gamma(L^2(E))$ and $\Lambda \subset E \oplus E^*$ denote a lattice bundle which is smoothly varying and has maximal rank $2k$ on an open dense conull subset $U$ of $M$. The Gabor system $\mathcal{G}(\Psi,\Lambda)$ is said to be a \emph{Gabor frame on $L^2$(E)-bundle} if for each $p \in U$, there exists a neighborhood $W_p \underset{open}{\subset} U$ and smooth maps $A,B : W_p \rightarrow (0, \infty)$ such that the following inequality holds :
    \vspace{2mm}
    \begin{center}
        $A(q) \norm{F_q}^2 \leq \sum_{X_q \in \Lambda_q} \abs{\langle F_q, \rho(X_q)\Psi_q\rangle}^2 \leq B(q) \norm{F_q}^2     
        \text{ ; } \forall q \in W_p \text{, } \forall F_q \in L^2(E_q)$
    \end{center}

\end{definition}

We now proceed to establish the existence of Gabor frames on $L^2(E)$-bundle corresponding to each Gabor frame in $L^2(\mathbb{R}^k)$ :

\begin{theorem}[\emph{Existence of Gabor frames on $L^2$-bundle}]\label{Main Theorem}
For every Gabor frame $\mathcal{G}(\Psi_{\mathbb{R}^k},\Lambda_{\mathbb{R}^k})$ in $L^2(\mathbb{R}^k)$, there exists a $L^2$-bundle section $\Psi : M \rightarrow L^2(E)$ and a lattice bundle $\Lambda \subset E \oplus E^*$ which is non-degenerate on an open dense conull subset $U$ of $M$ such that $\mathcal{G}(\Psi,\Lambda)$ is a Gabor frame on $L^2(E)$-bundle.
\end{theorem}

\begin{proof}
Since $M$ is a closed smooth manifold, it admits a CW complex decomposition $M_0 \subset...\subset M_n =M$ where each $M_r$ represents an embedded $r$-skeleton of the CW structure. Let $M^0:=M\setminus\bigcup_{r=0}^{n-1}M_r$. Note that, $M^0$ is an open dense conull subset of $M$ as each lower dimensional skeleton  $M_r$ is a closed subset and is of measure zero. As $M^0$ is open, it also inherits the smooth structure from $M$. Furthermore, $M^0 = \bigsqcup_{j\geq1}M^0_j$, where each $M_j^0$ denotes a connected component of $M^0$ which is diffeomorphic to the standard open ball $B^n$. 

Note that, for each $ j \geq 1$, the restricted projection map 
$\pi_E : E\lvert_{M_j^0} \rightarrow M_j^0 $ is a smooth subbundle with restricted bundle metric $g_E$ since $M_j^0$ is an embedded submanifold of $M$. As $M_j^0$ is diffeomorphic and hence homeomorphic to the open ball $B^n$, it is a contractible space. Hence, the restricted vector bundle on $M_j^0$ admits a smooth trivialization. For each $j \geq 1$, let $\Phi_j : E\lvert_{M_j^0} \rightarrow M_j^0 \times \mathbb{R}^k$ denote such a smooth trivialization map. The existence of trivialization $\Phi_j$ implies existence of an ordered basis frame $(u_i^j)_{i=1}^k$ on $E\lvert_{M_j^0}$ given by $u_i^j(p):=\Phi_j^{-1}(p,e_i); \forall 1 \leq i \leq k$, where $(e_i)_{i=1}^k$ denotes the standard basis of $\mathbb{R}^k$.

Corresponding to ordered basis frame $(u_i^j)_{i=1}^k$ on $M_j^0$, there exists an unique ordered orthogonal basis system $(\tilde v_i^j)_{i=1}^k$ via Gram-Schmidt procedure on each fiber of $E\lvert_{M_j^0}$ defined as follows :
\begin{align*}
    \tilde v_1^j(p) := u_1^j(p)/g_{E_p}(u_1^j(p),u_1^j(p))
   \\ \tilde v_2^j(p) := u_2^j(p) - ( g_{E_p}(u_2^j,\tilde v_1^j)/g_{E_p}(\tilde v_1^j, \tilde v_1^j)) \tilde v_1^j(p)
   \\ \vdots
    \\ \tilde v_k^j(p):= u_k^j(p) - \sum_{i=1}^{k-1} proj_{\tilde v_i^j(p)}(u_k^j(p))
\end{align*}

From above equations, we deduce that the Gram-Schmidt orthogonalization procedure in fact produces smooth orthogonal basis frame $(\tilde v_i^j)_{i=1}^k$ on $M_j^0$ since bundle metric $g_E$ and projection maps with respect to smooth sections are smooth. Let $(v_i^j)_{i=1}^k$ denote the corresponding smooth orthonormal basis frame on $M_j^0$ with respect to $(\tilde v_i^j)_{i=1}^k$. Let $(\xi_i^j)_{i=1}^k$ denote the corresponding dual smooth orthonormal basis frame of $(v_i^j)_{i=1}^k$ on $M_j^0$. 

With respect to the orthonormal basis frame $(v_i^j)_{i=1}^k$ on $M_j^0$, for each $p \in M_j^0$, we define a linear map $T_p: E_p \rightarrow \mathbb{R}^k$ by $T_p(v):= \sum_{i=1}^k g_{E_p}(v,v_i^j) e_i$, where $(e_i)_{i=1}^k$ denotes the standard basis for $\mathbb{R}^k$. This procedure defines a map $T: E\lvert_{M_j^0} \rightarrow M_j^0 \times \mathbb{R}^k$ given by $T(p,v):=(p,T_p(v))$. 

We claim that $T$ is a smooth vector bundle isomorphism from $E\lvert_{M_j^0}$ to the product bundle $M_j^0 \times \mathbb{R}^k$ and furthermore, $T$ is an orthogonal transformation.

It is clear that $T$ is fiberwise invertible orthogonal transformation since it sends orthonormal basis $(v_i^j)_{i=1}^k$ to the standard orthonormal basis of $\mathbb{R}^k$. Thus if we can show that $T^{-1}:M_j^0 \times \mathbb{R}^k \rightarrow E\lvert_{M_j^0}$ is a diffeomorphism, then $T$ will be a smooth global trivialization with $(v_i^j)_{i=1}^k$ as its associated orthonormal global basis frame and therefore $T$ will be smooth vector bundle isomorphism over $M_j^0$.

Given any $q \in M_j^0$, we have the smooth trivialization $\Phi_j : E\lvert_{M_j^0} \rightarrow M_j^0 \times \mathbb{R}^k$ defined previously. Since $\Phi_j$ is a diffeomorphism, if we can show that $\Phi_j \circ T^{-1} : M_j^0 \times \mathbb{R}^k \rightarrow M_j^0 \times \mathbb{R}^k$ is a diffeomorphism, it follows that $T^{-1}$ is a diffeomorphism.

For each of the smooth sections $(v_i^j)_{i=1}^k$, the composition map $\Phi_j \circ v_i^j : M_j^0 \rightarrow M_j^0 \times \mathbb{R}^k$ is smooth, and thus there exist smooth functions $v_{i1}^j,...,v_{ik}^j : M_j^0 \rightarrow \mathbb{R}$ such that $\Phi_j \circ v_i^j(p) = (p, (v_{i1}^j(p),...,v_{ik}^j(p)))$. Thus we have, $\Phi_j \circ T^{-1}(p,(c_1,...,c_k))=(p,(v_{i1}^j(p),...,v_{ik}^j(p)))$ which is clearly smooth.

To show that $(\Phi_j \circ T^{-1})^{-1}$ is smooth, note that the matrix $(v_{ir}^j(p))_{1\leq i,r \leq k}$ is invertible for each $p \in M_j^0$ as $(v_i^j)_{i=1}^k$ is a basis for each $E_p$. Let $(\tau_{ir}^j(p))_{1\leq i,r\leq k}$ denote the corresponding inverse matrix of $(v_{ir}^j(p))_{1\leq i,r \leq k}$. Because matrix inversion is a smooth map from $GL_k(\mathbb{R})$ to itself, the functions $\tau_{ir}^j$ are smooth. It follows from the computations in the preceding paragraph that $(\Phi_j \circ T^{-1})^{-1}(p,(d_1,...,d_k)) = (p, (\sum_{i=1}^k d_i \tau_{i1}(p),..., \sum_{i=1}^k d_i \tau_{ik}(p)))$ where, $(d_1,...,d_k)$ are coordinates in $(v_i^j)_{i=1}^k$ basis. From the above expression, smoothness of $(\Phi_j \circ T^{-1})^{-1}$ is clear.

This establishes our claim that $T^{-1}$ is a diffeomorphism and therefore $T$ is a smooth vector bundle isomorphism over $M_j^0$.

Corresponding to above smoothly varying family of orthogonal transformations $T_p$ for each $p \in M_j^0$, we define corresponding family of linear operators $U_p : L^2(E_p) \rightarrow L^2(\mathbb{R}^k)$ by $U([f]_{L^2(E_p)}):=[f \circ T_p^{-1}]_{L^2(\mathbb{R}^k)}$. Note that, $U_p$ is a unitary operator for each $p$.

We also define the bundle map $S : E \oplus E^* \lvert _{M_j^0} \rightarrow \mathbb{R}^{2k}$ by $S(v,\xi) = (Tv, (T^*)^{-1}\xi)$, where $T$ denotes the smooth bundle isomorphism discussed above. As $T$ is a smooth bundle isomorphism, it implies that $T^*$ is also a smooth bundle isomorphism. Hence, $S$ is a smooth bundle isomorphism.

We define $\Lambda\lvert_{M_j^0} := S^{-1}(\Lambda_{\mathbb{R}^k})$. For each $p \in M_j^0$, $\Lambda$ is a non-degenerate fiberwise lattice as $S$ is a fiberwise linear isomorphism. Furthermore, for each $j \geq 1$, $\Lambda$ is smoothly varying on $M_j^0$ as it is generated by $2k$ smooth orthonormal sections $(v_i^j,0)_{i=1}^k$ and $(0, \xi_i^j)_{i=1}^k$. Hence, $\Lambda$ is a lattice bundle on $M$.

Let $\Psi: M \rightarrow L^2(E)$ be defined as $\Psi(p):=0$ if $p \in M \setminus M^0$ and $\Psi(p):=U_p^{-1}(\Psi_{\mathbb{R}^k})$ if $p \in M_j$ for some $j \geq 1$. As $M^0 = \bigsqcup_{j\geq1}M_j^0$, $\Psi$ is well-defined on $M$ and furthermore, $\pi \circ \Psi = Id_M$. Note that, $\norm{\Psi} : M \rightarrow \mathbb{R}$ is given by $\|{\Psi}\|_{M^0}= \|\Psi_{\mathbb{R}^k}\|$ and $\norm{\Psi}_{M\setminus M^0}= 0$. Hence, $\norm{\Psi}$ is a measurable map and hence $\Psi \in \Gamma (L^2(E))$.

Hence, $\mathcal{G}(\Psi,\Lambda)$ is a Gabor system on $L^2(E)$-bundle. We claim that it is a Gabor frame on $L^2(E)$-bundle.

For each $p \in M^0$, there exists $j \geq 1$ such that $p \in M_j^0 \underset{open}{\subset} M^0$. Let $A$ and $B$ denote a positive lower and upper frame bound respectively of the Gabor frame $\mathcal{G}(\Psi_{\mathbb{R}^k},\Lambda_{\mathbb{R}^k})$.
By transfer principle \ref{transfer_principle}, $\mathcal{G}(\Psi_p,\Lambda_p)$ is a Gabor frame for each $p \in M_j^0$, for each $j \geq 1$, where we can choose constant lower and upper frame bounds $A$ and $B$ respectively. As the frame bounds can be chosen to be constant and hence smooth on each connected component $M_j^0$ of $M^0$, it implies that the Gabor system $\mathcal{G}(\Psi,\Lambda)$ is a Gabor frame on the $L^2(E)$-bundle.

\end{proof}

\begin{remark}
    Note that, since the Gram-Schmidt procedure is pointwise, there is no issue in establishing smoothness for the orthogonal basis frame even if norms of elements of the ordered basis frame $(u_i^j)_{i=1}^k$ become unbounded as $p \in M_j^0$ tends to boundary. The role of smooth sections is necessary to generate a smooth lattice bundle. 
 \end{remark}   

\begin{remark} 
    Once a Gabor frame is fixed in $L^2(\mathbb{R}^k)$, any choice of orthogonal basis in a fiber generates a corresponding Gabor frame in the fiber via transfer principle \ref{transfer_principle}. The proof method described above can in fact be used to pull back smoothly varying Gabor frames in $L^2(\mathbb{R}^k)$ to get a Gabor frame on the $L^2$-bundle instead of just pulling back a fixed Gabor frame on $L^2(\mathbb{R}^k)$.
\end{remark}

\begin{remark}
    In the above theorem, the property of base space being a smooth manifold was primarily used to establish the existence of CW complex decomposition embedded within the base space (not just homotopy equivalent to it), which in turn allowed us to find an open dense conull set whose each connected component is contractible. Note that, there exist topological manifolds which do not admit a CW complex decomposition.
\end{remark}

\begin{remark} As discussed previously in remark \ref{remark19}, in \cite{liontou2023gaborframeshigherdimensional}, Liontou-Marcolli define a notion of framed lattice bundle which is required to be non-degenerate only on an open dense set. An open dense set in $M$ is not necessarily of full measure.
In our setup, if we remove the conull condition from the definition of lattice bundle, the following argument can be used to prove the existence of such Gabor frames on any smooth, oriented, rank-k real vector bundle over a closed, smooth, oriented manifold $M$ by deleting a fat Cantor set :
    
Equip the manifold $M$ with a Riemannian metric $g$. Fix any $0 < \epsilon < vol_g(M)$. Since $M$ is separable, it admits a countable dense subset $\{p_j\}_{j=1}^\infty$. For each $j \geq 1$,  pick a radius \(r_j > 0\) small enough so that the geodesic ball $B_g(p_j,r_j)$ around \(p_{j}\) has volume at most \(\frac{\varepsilon }{2^{j}}\). Define an open set $U$ to be union of all the geodesic balls $B_g(p_j,r_j)$. Note that, $U$ is an open dense set and its complement has a positive volume strictly greater than $vol_g(M)-\epsilon$. 

As geodesic balls are contractible, the vector bundle over each $B_g(p_j,r_j)$ is trivial. Using the same argument as in the previous proof, we can now produce a Gabor frame on each such ball via a choice of Gabor frame on $L^2(\mathbb{R}^k)$ and transfer principle. This is sufficient to establish the existence of Gabor frame on the vector bundle over $M$ for which the lattice bundle is degenerate on a nowhere dense set $M\setminus U$ whose measure is strictly greater than $vol_g(M)-\epsilon$.
\end{remark}

\subsection{Gabor frames under pullback operation on vector bundles}\label{2.4}
In \cite{MR4686989} and \cite{liontou2023gaborframeshigherdimensional}, a notion of Gabor frames has been defined over the pullback bundle of the tangent bundle of the base space. In this spirit, we wish to study how the pullback bundle operation interacts with Gabor frames in our current framework. 

Suppose that $N$ and $M$ are closed, orientable smooth manifolds and $f : N \rightarrow M$ is a smooth submersion. Let $\pi_E : E \rightarrow M$ be a real rank k oriented smooth vector bundle equipped with a bundle metric $g_E$. With respect to $f$ and $\pi_E$, we define the pullback bundle by $f^*E:=\{(n,e) \in N \times E \lvert f(n)=\pi_E(e) \} \subset N \times E$ and equip it with the subspace topology and the projection map $\pi_{f^*E}:f^*E \rightarrow N$ given by the projection onto the first factor. Note that, $(f^*E,\pi_{f^*E},N)$ is a real rank k oriented smooth vector bundle since these properties are induced from the vector bundle $(E,\pi_E,M)$. Let $f^*E$ be equipped with the bundle metric defined by $g_{f^*E}:= f^*g_E$. Let $L^2(f^*E)$ denote the $L^2$-bundle corresponding to the induced orientation and the bundle metric $g_{f^*E}$. 

Corresponding to each $\Psi_E \in \Gamma(L^2(E))$, define $\Psi_{f^*E}:N \rightarrow L^2(f^*E)$ by $\Psi_{f^*E}(n):=\Psi_{E}(f(n))$. Now, corresponding to each lattice bundle $\Lambda_E = \bigsqcup_{p \in M} \Lambda_p$ in $E \oplus E^*$, define $\Lambda_{f^*E}:=\bigsqcup_{n \in N}\Lambda_{f(n)} \subset f^*E \oplus (f^*E)^*$. With respect to this setup, we have the following result :
\begin{proposition}
If $\mathcal{G}(\Psi_E,\Lambda_E)$ is a Gabor frame on $L^2(E)$-bundle then $\mathcal{G}(\Psi_{f^*E},\Lambda_{f^*E})$ is a Gabor frame on $L^2(f^*E)$-bundle with the same lower and upper Gabor frame bounds. 
\end{proposition}

\begin{proof} Observe that, $\|\Psi_{f^*E}\| = \|\Psi_E\| \circ f$. As $\Psi_E \in \Gamma(L^2(E))$ and $f$ is a smooth submersion, $ \|\Psi_E\| \circ f$ is a measurable map. This proves that $\Psi_{f^*E} \in \Gamma(L^2(f^*E))$. Let $U$ denote an open dense conull subset of $M$ on which the lattice bundle $\Lambda$ is smoothly varying and non-degenerate. $f^{-1}(U)$ is an open subset of $N$ due to continuity of $f$. Also, $f^{-1}(U)$ is a dense subset of $N$ since $f$ is an open map. Finally, $f^{-1}(U)$ is a conull subset of $N$ since $f$ is a smooth submersion. Thus by definition of $\Lambda_{f^*E}$, it is smoothly varying and non-degenerate on $f^{-1}(U)$ which is an open, dense, conull subset of $N$. Hence $\Lambda_{f^*E}$ is a lattice bundle on $f^*E \oplus (f^*E)^*$.

Let $n \in f^{-1}(U)$ and $f(n)=m$, for some $m \in U$. As $\mathcal{G}(\Psi_E,\Lambda_E)$ is a Gabor frame on $L^2(E)$-bundle, by definition there exists a neighborhood $W_m \underset{open}{\subset} U$ such that $m \in W_m$ and smooth maps $A,B: W_m \rightarrow (0,\infty)$ such that the Gabor frame inequality holds for all $p \in W_m$ and for all $F_p \in L^2(E_p)$ with $A$ and $B$ serving as lower and upper frame bounds respectively.

Then $f^{-1}(W_m) \underset{open}{\subset} f^{-1}(U)$ is a neighborhood of $n$. Define maps $\tilde A, \tilde B : f^{-1}(W_m) \rightarrow (0, \infty)$ by $\tilde A(q):= A(f(q))$ and $\tilde B(q):= B(f(q))$, for all $q \in f^{-1}(W_m)$. Smoothness of $A, B$ and $f$ implies that $\tilde A, \tilde B$ are smooth maps. Furthermore by definition of pullback bundle, $(f^*E)_q=E_{f(q)}$. Since Gabor frame inequality holds for all $p \in W_m$ and for all $F_p \in L^2(E_p)$ with $A$ and $B$ serving as lower and upper frame bounds respectively, it implies that Gabor frame inequality holds for all $q \in f^{-1}(W_m)$ and for all $F_q \in L^2((f^*E)_q)$ with $\tilde A$ and $\tilde B$ serving as lower and upper frame bounds respectively. Hence $\mathcal{G}(\Psi_{f^*E},\Lambda_{f^*E})$ is a Gabor frame on $L^2(f^*E)$-bundle.

\end{proof}

\section{Applications of Gabor frames on vector bundles}\label{3}

\subsection{Transport equation on $TS^n$ with respect to the geodesic vector field}\label{3.1}
The transport equation is a first-order partial differential equation governing the dissipation-free advection of a conserved quantity along characteristic curves. It models transport processes in fluid dynamics, kinetic theory, and continuum mechanics. On the tangent bundle $TS^n$, with respect to the geodesic vector field, the equation describes collisionless, force-free motion of particles along the geodesics of $S^n$ equipped with a Riemannian metric $g$. This setting is useful for demonstrating how curvature affects phase-space evolution and for establishing stability benchmarks for numerical schemes on manifolds. We first describe the setup of the problem:

Let $\iota : S^n \rightarrow \mathbb{R}^{n+1}$ denote the standard embedding of the unit sphere in $\mathbb{R}^{n+1}$ which is equipped with the standard Euclidean metric $g_{\mathbb{R}^{n+1}}$. Define a Riemannian metric $g_{\mathrm{round}}$ on $S^n$ as follows :
\begin{align*}
    g_{\mathrm{round}}:= \iota^*g_{\mathbb{R}^{n+1}}
\end{align*}

Let $X_{g_{\mathrm{round}}} : TS^n \rightarrow T(TS^n)$ be the unique geodesic vector field associated with round metric $g_{\mathrm{round}}$. The integral curves of this vector field are precisely of the form $t \rightarrow (\gamma_{(x,v)}(t),\dot\gamma_{(x,v)}(t))$, where $\gamma_{(x,v)}$ is the unique geodesic such that $\gamma_{(x,v)}(0)=x$ and $\dot\gamma_{(x,v)}(0)=v$. As $S^n$ is compact, geodesics exist for all time $t\in \mathbb{R}$. These integral curves form a family of non-intersecting curves that foliate $TS^n$.

With respect to the standard orientation and the bundle metric $g_{\mathrm{round}}$, let us define the fiberwise $L^2$-spaces using the Lebesgue measure on each fiber of $TS^n$. Let $\mathcal{G}(h,L)$ be a Gabor frame on the $L^2$-bundle associated with $TS^n$ such that it is a fiberwise Gabor frame at all points except the south pole $S$, and such that the Gabor system has been obtained by pulling back a single Gabor frame $\mathcal{G}(h_{\mathbb{R}^n}, L_{\mathbb{R}^n})$ on $L^2(\mathbb{R}^n)$ via the transfer principle using an orthonormal trivialisation on $S^n \setminus \{S\}$.

Suppose $f_0: TS^n \rightarrow \mathbb{C}$ is a smooth function which is $L^2$-integrable with respect to the Liouville measure on $TS^n$. As the Liouville measure is locally a product of base measure and fiber measure, we conclude that $f_0|_{T_xS^n} \in L^2(T_xS^n)$, for all $x \in S^n$.

Further assume that the only known data about the values of $f_0$ is the following collection of Gabor frame coefficients :
\begin{center}
$\{ \langle f_0|_{T_xS^n}, \rho(l_x)h_x \rangle_{L^2(T_xS^n)} \mid l_x \in L_x, x \in S^n \setminus\{S\}\}$
\end{center}

Consider the following transport equation on $TS^n$ :
\begin{align}
   \partial_tf + X_{g_{\mathrm{round}}}(f) = 0 \\
  \{ \langle f_0|_{T_xS^n}, \rho(l_x)h_x \rangle_{L^2(T_xS^n)} \mid l_x \in L_x, x \in S^n \setminus\{S\}\}
\end{align}

To solve the transport equation, we first recover the initial function $f_0$. Let $\mathcal{G}(\tilde h_{\mathbb{R}^n},L_{\mathbb{R}^n})$ denote the dual Gabor frame of $\mathcal{G}(h_{\mathbb{R}^n},L_{\mathbb{R}^n})$. Using the same orthonormal trivialization and transfer principle, we obtain a family $\mathcal{G}(\tilde h, L)$ of dual Gabor frames on the $L^2$-bundle. With respect to this choice, we have the following :

If $x \neq S$ and $v \in T_xS^n$, then $f_0|_{T_xS^n}(v)= \sum_{l_x \in L_x} \langle f_0|_{T_xS^n}, \rho(l_x)h_x \rangle \, \rho(l_x)\tilde h_x(v)$. If $x = S$, then since $f_0$ is smooth on $TS^n$, we can recover $f_0|_{T_SS^n}$ using the sequential criterion for continuity. We now discuss the method of characteristics to obtain the solution of the equation.

Let $\varphi_s : TS^n \rightarrow TS^n$ denote the geodesic flow generated by $X_{g_{\mathrm{round}}}$. Along the characteristic curves $s \mapsto (\varphi_s(x,v), t+s)$ in $TS^n \times \mathbb{R}$, the function $f$ remains constant:
\begin{align*}
\frac{d}{ds} f(\varphi_s(x,v),t+s) = (\partial_tf + X_{g_{\mathrm{round}}}f)(\varphi_s(x,v), t+s)=0   
\end{align*}

Thus, for all $(x,v,t) \in TS^n \times \mathbb{R}$ and $s \in \mathbb{R}$,
\begin{align*}
    f(x,v,t)=f(\varphi_{-s}(x,v), t-s)
\end{align*}

For the round metric on $S^n$, the geodesic flow at time $-s$ is explicitly given by

\[  \varphi_{-s}(x,v) =
\begin{cases}
    (cos(\|v\|s)x-sin(\|v\|s)\frac{v}{\|v\|},\|v\|sin(\|v\|s)x+cos(\|v\|s)v) & \text{if }  v\neq0
    
   \\ (x,0) & \text{if }  v=0
\end{cases}
\]
\\
For $v \neq 0$, setting $s=-t$ traces the point $(x,v,t)$ to its unique intersection with the initial hypersurface $TS^n \times \{0\}$ at $(\varphi_{-t}(x,v),0)$, giving the following unique solution:
\begin{align*}
f(x,v,t)=f_0(\varphi_{-t}(x,v))=f_0(cos(\|v\|t)x-sin(\|v\|t)\frac{v}{\|v\|},\|v\|sin(\|v\|t)x+cos(\|v\|t)v)
\end{align*}

For the case of $v=0$, we have
\begin{align*}
f(x,0,t)= f_0(\varphi_{-t}(x,0))=f_0(x,0) 
\end{align*}

This establishes the existence as well as uniqueness of the solution of the transport equation for the initial function $f_0$. The smoothness of $f_0$ and the geodesic flow $\varphi_s$ together imply the smoothness of the solution $f$. 

We are now in a position to state an existence result for Gabor frames over geodesics such that the Gabor frame coefficients of the solution $f$ remain invariant along a characteristic curve:

\begin{theorem}\label{Theorem2}
Let $(S^n,g_{\mathrm{round}})$ denote the unit $n$-sphere with standard round metric. Let $f : TS^n \times \mathbb{R} \rightarrow \mathbb{C}$ be the unique smooth solution of the homogeneous transport equation on $TS^n$ with respect to the geodesic vector field $X_{g_\mathrm{round}}$ and prescribed smooth initial function $f_0$ which is $L^2$-integrable with respect to the Liouville measure on $TS^n$. Let $\gamma_{(x_0,v_0)}$ denote the unique geodesic for which $\gamma_{(x_0,v_0)}(0)=x_0$ and $\dot \gamma_{(x_0,v_0)}(0)=v_0$ and let $(x(t),v(t)):=(\gamma_{(x_0,v_0)}(t), \dot \gamma_{(x_0,v_0)}(t))$. Then there exists a Gabor frame $\mathcal{G}(\Psi_{\gamma_{(x_0,v_0)}},\Lambda_{\gamma_{(x_0,v_0)}}):=\bigsqcup_{p \in \gamma_{(x_0,v_0)}} \mathcal{G}(\Psi_p,\Lambda_p)$ on $L^2(TS^n\lvert_{\gamma_{(x_0,v_0)}})$-bundle with a dual Gabor frame $\tilde \Psi_p$ in each fiber $L^2(T_pS^n)$ such that the following equality holds for each $t \in \mathbb{R}$ :

\begin{align*}
    f_t\lvert_{T_{x(t)}S^n}(v(t)) = \sum_{\lambda_{x(t)}\in \Lambda_{x(t)}}  \langle f_0\lvert_{T_{x_0}S^n}, \rho(\lambda_{x_0})\Psi_{x_0} \rangle   \rho(\lambda_{x(t)}\Psi_{x(t)}) \tilde \Psi_{x(t)}(v(t))
\end{align*}

\end{theorem}

\begin{proof}
Let $\mathcal{G}(\Psi_{x_0},\Lambda_{x_0})$ be a Gabor frame on $L^2(T_{x_0}S^n)$ with $\tilde \Psi_{x_0}$ as a dual Gabor frame. Let $\mathcal{B}_{x_0}$ denote an ordered orthonormal basis at $T_{x_0}S^n$. For each $t \in \mathbb{R}$, $(x(t),v(t)) =(\gamma_{(x_0,v_0)}(t),\dot \gamma_{(x_0,v_0)}(t)) = \varphi_t(x_0,v_0)$. 

As the solution $f$ remains constant along the characteristic curve, we know that
\begin{align}
    f_t\lvert_{T_{x(t)}S^n}(v(t))=f(x(t),v(t),t)=f_0(x_0,v_0)=f_0\lvert_{T_{x_0}S^n}(v_0) 
\end{align}

Let $T_{(x(t),v(t))} : T_{x_0}S^n \rightarrow T_{x(t)}S^n$ denote the linear isomorphism induced by the parallel transport of tangent vectors along the geodesic $\gamma_{(x_0,v_0)}$. Note that, $T_{(x(t),v(t))}$ is in fact a linear isometry since the parallel transport is via Levi-Civita connection which is compatible with the round metric (see \cite{MR3887684}). Let $\mathcal{B}_{(x(t),v(t))}:=T_{(x(t),v(t))}(\mathcal{B}_{x_0})$ denote an orthonormal basis at $T_{x(t)}S^n$. Furthermore, $T_{(x(t),v(t))}(v_0)=v(t)$.

Let $U_{(x(t),v(t))} : L^2(T_{x_0}S^n) \rightarrow L^2(T_{x(t)}S^n)$ and $S_{(x(t),v(t))}: T_{x_0}S^n \oplus T_{x_0}^*S^n \rightarrow T_{x(t)}S^n \oplus T_{x(t)}^*S^n$ denote the induced unitary and linear isomorphisms respectively which are associated to the map $T_{(x(t),v(t))}$ via transfer principle. Applying the transfer principle, we conclude that $\mathcal{G}(U_{(x(t),v(t))}\Psi_{x_0},S_{(x(t),v(t))}\Lambda_{x_0})$ is a Gabor frame at $L^2(T_{x(t)}S^n)$ with dual Gabor frame $U_{(x(t),v(t))}\tilde \Psi_{x_0}$. Since unitary maps keep the fiberwise $L^2$-norm constant, the given family of windows is a measurable section of the $L^2(TS^n\lvert_{\gamma_{(x_0,v_0)}})$-bundle. The given family of lattices is non-degenerate and smoothly varying everywhere since the parallel transport map is linear isometry and smoothly varying. Hence, the given family of fiberwise Gabor frames is a Gabor system on $L^2(TS^n\lvert_{\gamma_{(x_0,v_0)}})$-bundle.

As the lower and upper frame bounds of $\mathcal{G}(U_{(x(t),v(t))}\Psi_{x_0},S_{(x(t),v(t))}\Lambda_{x_0})$ are always equal to the lower and upper frame bounds of $\mathcal{G}(\Psi_{x_0},\Lambda_{x_0})$, we conclude that $\mathcal{G}(\Psi_{\gamma_{(x_0,v_0)}},\Lambda_{\gamma_{(x_0,v_0)}}):= \bigsqcup_{x(t) \in \gamma_{(x_0,v_0)}} \mathcal{G}(U_{(x(t),v(t))}\Psi_{x_0},S_{(x(t),v(t))}\Lambda_{x_0})$ is a Gabor frame on the $L^2$-bundle over the geodesic $\gamma_{(x_0,v_0)}$ with $U_{(x(t),v(t))}\tilde \Psi_{x_0}$ as a dual Gabor frame in each fiber $L^2(T_{x(t)}S^n)$.

Fix $t \in \mathbb{R}$. Let $g\lvert_{T_{x(t)}S^n}:=U_{(x(t),v(t))}(f_0\lvert_{T_{x_0}S^n})$. Note that, 
\begin{align}
g\lvert_{T_{x(t)}S^n}(v(t))
=U_{(x(t),v(t))}f_0\lvert_{T_{x_0}S^n}(v(t))
=f_0\lvert_{T_{x_0}S^n}((T_{(x(t),v(t))})^{-1}(v(t)))
=f_0\lvert_{T_{x_0}S^n}(v_0)
\end{align}

Furthermore as transfer principle preserves Gabor frame coefficients, for each $\lambda_{x_0}\in\Lambda_{x_0}$ we have, 
\begin{align*}
    \langle f_0\lvert_{T_{x_0}S^n}, \rho(\lambda_{x_0})\Psi_{x_0} \rangle_{L^2(T_{x_0}S^n)}
    &=\langle U_{(x(t),v(t))} f_0\lvert_{T_{x_0}S^n}, \rho(S_{(x(t),v(t))}\lambda_{x_0}) U_{(x(t),v(t))} \Psi_{x_0}     \rangle_{L^2(T_{x(t)}S^n)}\\
    &=\langle g\lvert_{T_{x(t)}S^n}, \rho(S_{(x(t),v(t))}\lambda_{x_0}) U_{(x(t),v(t))} \Psi_{x_0}     \rangle_{L^2(T_{x(t)}S^n)}
\end{align*}

Thus for any $u \in T_{x(t)}S^n$,
\begin{align}
g\lvert_{T_{x(t)}S^n} (u)
&= \sum_{\lambda_{x_0}\in \Lambda_{x_0}} \langle g\lvert_{T_{x(t)}S^n}, \rho(S_{(x(t),v(t))}\lambda_{x_0}) U_{(x(t),v(t))} \Psi_{x_0}     \rangle\rho(S_{x(t),v(t)}\lambda_{x_0}) U_{(x(t),v(t))}\tilde\Psi_{x_0}(u)\\
&= \sum_{\lambda_{x_0}\in \Lambda_{x_0}}  \langle f_0\lvert_{T_{x_0}S^n}, \rho(\lambda_{x_0})\Psi_{x_0} \rangle \rho(S_{x(t),v(t)}\lambda_{x_0}) U_{(x(t),v(t))}\tilde\Psi_{x_0}(u)
\end{align}

From equation (3.3) and (3.4), we have 
\begin{align*}
    f_t\lvert_{T_{x(t)}S^n}(v(t)) = g\lvert_{T_{x(t)}S^n}(v(t))
\end{align*}

Thus from equation (3.6) we conclude that,
\begin{align*}
    f_t\lvert_{T_{x(t)}S^n}(v(t)) = \sum_{\lambda_{x_0}\in \Lambda_{x_0}}  \langle f_0\lvert_{T_{x_0}S^n}, \rho(\lambda_{x_0})\Psi_{x_0} \rangle \rho(S_{x(t),v(t)}\lambda_{x_0}) U_{(x(t),v(t))}\tilde\Psi_{x_0}(v(t))
\end{align*}

\end{proof}

\begin{remark}
    The above solution strategy does not imply that the Gabor decomposition of the function is preserved at all points of the domain. It only implies that the frame coefficients are preserved along the points of the domain which lie on the characteristic curve since the frame coefficients are sensitive to the choice of tangent vector $v$.
\end{remark}

\begin{remark}
Let $(M,g)$ denote a closed, smooth, oriented Riemannian manifold. If we consider the analogous problem of solving transport equation on $TM$ with respect to the geodesic vector field $X_g : TM \rightarrow T(TM)$ and the data of Gabor frame coefficients of initial solution specified on an open dense conull set of $M$, then the same solution strategy works as described previously for $(S^n,g_{\mathrm{round}})$ and we are also able to conclude the existence of Gabor frames over geodesics for which Gabor frame coefficients of the solution remain invariant along a characteristic curve. The primary advantage with demonstrating the case of $(S^n,g_{\mathrm{round}})$ lies in the fact that the explicit equations for geodesic flow are well-known, which makes the computational implementation of the solution scheme feasible. In a work in progress joint with Ambuj Pandey \cite{SphereTrans}, the authors present a numerical implementation of the solution strategy and proof scheme for the case of $(S^n,g_{\mathrm{round}})$ .
\end{remark}

\subsection{Construction of Gabor frames on vector bundles via parallel transport}\label{3.2}
We generalise the Gabor frame construction strategy in the above proof scheme to an open cover of the vector bundle consisting of local trivialisations, using the concept of parallel transport. Our current setup consists of a smooth, oriented, rank-$k$ real vector bundle $(E, \pi_E,M)$ over the base space $M$, which is a closed, oriented, smooth $n$-dimensional manifold. Furthermore, we assume that $E$ is equipped with a bundle metric $g_E$ and that $M$ is equipped with a volume form $\omega$.

Choose a Riemannian metric $g_M$ on $M$ such that the Riemannian volume form $\mathrm{vol}_{g_M}$ is equal to $\omega$. With respect to this metric, let $\{U_\alpha\}_{\alpha \in J}$ be an open cover of $M$ such that each $U_{\alpha}$ is diffeomorphic to the standard open ball $B^n$. Foliate $B^n$ by radial lines emanating from its centre. Let $p_{\alpha} \in U_{\alpha}$ be the point corresponding to the centre, and let $\gamma_{(p_{\alpha},\theta)} : [0,1) \rightarrow U_{\alpha}$ denote the corresponding foliating curves in $U_{\alpha}$ indexed by the centre $p_{\alpha}$ and a radial direction $\theta \in B^n$.

\begin{theorem}\label{Theorem3}
  Let $\nabla^E$ denote a connection on $E$ which is metric compatible with $g_E$. Then for each $\alpha \in J$ and $\theta \in B^n$, there exists a Gabor frame $\mathcal{G}(\Psi_{\gamma_{(p_\alpha,\theta)}},\Lambda_{\gamma_{(p_\alpha,\theta)}}):= \bigsqcup_{t \in [0,1)} \mathcal{G}(\Psi_{\gamma_{(p_{\alpha},\theta)}(t)}, \Lambda_{\gamma_{(p_{\alpha},\theta)}(t)})$ on the $L^2(E \lvert_{\gamma_{(p_{\alpha},\theta)}})$-bundle with a dual Gabor frame $\tilde \Psi_{\gamma_{(p_{\alpha},\theta)}(t)} $ in each fiber $L^2(E_{{\gamma_{(p_{\alpha},\theta)}(t)}})$ which is generated by the parallel transport map with respect to $\nabla^E$.
\end{theorem}

\begin{proof}
Let $\mathcal{G}(\Psi_{p_{\alpha}},\Lambda_{p_{\alpha}})$ be a Gabor frame on $L^2(E_{p_\alpha})$ with $\tilde \Psi_{p_{\alpha}}$ as a dual Gabor frame. Let $\mathcal{B}_{p_{\alpha}}$ denote an ordered orthonormal basis at $E_{p_{\alpha}}$.
For any $t \in [0,1)$, let $T_{\gamma_{(p_\alpha,\theta)}(t)} : E_{p_{\alpha}} \rightarrow E_{\gamma_{(p_{\alpha},\theta)}(t)}$ denote the linear isomorphism induced by the parallel transport with respect to the connection $\nabla^E$. Note that, $T_{\gamma_{(p_\alpha,\theta)}(t)}$ is in fact a linear isometry as the connection $\nabla^E$ is compatible with the bundle metric $g_E$ (see \cite{MR2431897}). Let $\mathcal{B}_{\gamma_{(p_\alpha,\theta)}(t)} : = T_{\gamma_{(p_\alpha,\theta)}(t)}(\mathcal{B}_{p_\alpha})$ denote an orthonormal basis at $E_{\gamma_{(p_\alpha,\theta)}(t)}$.

Let $U_{\gamma_{(p_\alpha,\theta)}(t)} : L^2(E_{p_\alpha}) \rightarrow L^2(E_{\gamma_{(p_\alpha,\theta)}(t)})$ and $S_{\gamma_{(p_\alpha,\theta)}(t)} : E_{p_\alpha} \oplus E_{p_\alpha}^* \rightarrow E_{\gamma_{(p_\alpha,\theta)}(t)} \oplus E_{\gamma_{(p_\alpha,\theta)}(t)}^*$ denote the induced unitary and linear isomorphisms respectively which are associated to the map $T_{\gamma_{(p_\alpha,\theta)}(t)}$ via transfer principle. Applying the transfer principle, we conclude that $\mathcal{G}(U_{\gamma_{(p_\alpha,\theta)}(t)}\Psi_{p_\alpha},S_{\gamma_{(p_\alpha,\theta)}(t)}\Lambda_{p_\alpha})$ is a Gabor frame at $L^2(E_{\gamma_{(p_\alpha,\theta)}(t)})$ with dual Gabor frame $U_{\gamma_{(p_\alpha,\theta)}(t)}\tilde\Psi_{p_\alpha}$. 

Since unitary maps keep the fiberwise $L^2$-norm constant, the given family of windows is a measurable section of the $L^2(E\lvert_{\gamma_{(p_\alpha,\theta)}})$-bundle. The given family of lattices is non-degenerate and smoothly varying everywhere since the parallel transport map is a linear isometry and smoothly varying. Hence, the given family of fiberwise Gabor frames is a Gabor system on $L^2(E\lvert_{\gamma_{(p_\alpha,\theta)}})$-bundle.

As the lower and upper frame bounds of $\mathcal{G}(U_{\gamma_{(p_{\alpha},\theta)}(t)}\Psi_{p_{\alpha}},S_{\gamma_{(p_{\alpha},\theta)}(t)}\Lambda_{p_{\alpha}})$ are always equal to the lower and upper frame bounds of $\mathcal{G}(\Psi_{p_{\alpha}},\Lambda_{p_{\alpha}})$, we conclude that $\mathcal{G}(\Psi_{\gamma_{(p_\alpha,\theta)}},\Lambda_{\gamma_{(p_\alpha,\theta)}}):= \bigsqcup_{t \in [0,1)} \mathcal{G}(U_{\gamma_{(p_{\alpha},\theta)}(t)}\Psi_{p_{\alpha}},S_{\gamma_{(p_{\alpha},\theta)}(t)}\Lambda_{p_{\alpha}})$ is a Gabor frame on the $L^2$-bundle over the curve $\gamma_{(p_{\alpha},\theta)}$ with $U_{\gamma_{(p_{\alpha},\theta)}(t)}\tilde \Psi_{p_{\alpha}}$ as a dual Gabor frame in each fiber $L^2(E_{{\gamma_{(p_{\alpha},\theta)}(t)}})$.

\end{proof}

\bibliographystyle{amsalpha} 
\bibliography{references} 

\end{document}